\documentclass[11pt,letterpaper]{article}
\usepackage[T1]{fontenc}
\usepackage{lmodern}
\usepackage[margin=1.12in]{geometry}
\usepackage{amsmath,amssymb,amsthm,microtype}
\usepackage[hidelinks]{hyperref}
\hypersetup{pdftitle={Lower bounds for cyclic bases of orders two and three},pdfauthor={Xingde Jia and Jian Shen}}
\newtheorem{theorem}{Theorem}
\newtheorem{lemma}[theorem]{Lemma}
\newtheorem{corollary}[theorem]{Corollary}
\newcommand{\Z}{\mathbb Z}
\newcommand{\rsum}{\mathbin{\widehat{+}}}
\newcommand{\ord}{\operatorname{ord}}
\title{Lower bounds for cyclic bases of orders two and three}
\author{Xingde Jia and Jian Shen\\[.4em]
\normalsize Department of Mathematics\\
\normalsize Texas State University\\
\normalsize San Marcos, TX 78666}
\date{}
\begin{document}
\maketitle
\begin{abstract}
Let $m(d,k)$ be the largest order of a cyclic group in which every element is a sum of at most $d$ elements of a fixed $k$-element set. We prove that $m(2,k)/k^2$ converges to a limit $C\ge\sqrt{2}-1$ and that the lower limit of $m(3,k)/k^3$ is at least $C/4$. We lift a basis of order two to a larger cyclic group in which it meets every coset of a subgroup, using asymptotically one element per coset. As an application, we obtain the lower bound $2C\ge 2(\sqrt{2}-1)$ for the lower limit of $G_k(3)/k^2$, where $G_k(3)$ is the largest exact order that can remain after deleting $k$ elements from an asymptotic basis of order at most three.
\end{abstract}

\section{Introduction}
Write $\Z_m=\Z/m\Z$. A set $A\subseteq\Z_m$ is a basis of order $d$ if every residue is a sum of at most $d$ elements of $A$. Repeated summands are allowed, and the empty sum represents zero. Let $m(d,k)$ be the largest $m$ for which such a basis has $k$ elements. Equivalently, $m(d,k)$ is the largest order of a directed circulant of outdegree $k$ and diameter at most $d$. Indeed, a walk from zero to $x$ records a sum of generators equal to $x$. Zero may be omitted from a generating set, and further nonzero residues may be adjoined whenever a construction uses fewer than $k$ generators and $m>k$.

In earlier work~\cite{JS}, we proved that the lower limit of $m(2,k)/k^2$ is at least $1/3$. In the directed circulant formulation, Bevan, Erskine, and Lewis~\cite[Theorem~3.6]{BEL} obtained the lower bounds $3/8$ and $9/125$ for the coefficients in orders two and three, respectively. We prove the following bounds.
\begin{theorem}\label{thm:main}
There is a constant $C$ such that
\begin{align}
 \lim_{k\to\infty}\frac{m(2,k)}{k^2}=C&\ge \sqrt{2}-1, \label{eq:quad}\\
 \liminf_{k\to\infty}\frac{m(3,k)}{k^3}&\ge\frac{C}{4}\ge\frac{\sqrt{2}-1}{4}. \label{eq:cubic}
\end{align}
\end{theorem}

For $A\subseteq\Z_{\ge0}$, let $\ord(A)$ denote the least positive integer $r$ such that every sufficiently large integer is a sum of exactly $r$ members of $A$. Put $\ord(A)=\infty$ if no such $r$ exists. Following the notation for deletion from asymptotic bases~\cite{Jia,JS}, let $G_k(3)$ be the supremum of $\ord(A\setminus F)$ over all $A$ with $\ord(A)\le3$ and all $k$-element sets $F\subseteq A$ for which $\ord(A\setminus F)<\infty$.
In~\cite[Theorem~3]{JS} we obtained $2/3$ as a lower bound for the lower limit of $G_k(3)/k^2$. The quadratic construction gives the following improvement.
\begin{corollary}\label{cor:delete}
For every positive integer $k$, $G_k(3)\ge 2m(2,k)-1$. Consequently,
\[
 \liminf_{k\to\infty}\frac{G_k(3)}{k^2}\ge 2C\ge 2(\sqrt{2}-1).
\]
\end{corollary}

The idea behind the quadratic construction can be seen by separating the two parity classes. Suppose a basis $Y$ with $Y+Y=\Z_m$ meets every coset of a subgroup $X$. In $\Z_{2m}$ take the elements $2x$ for $x\in X$ and the elements $2y+1$ for $y\in Y$. A mixed pair covers each odd residue because $X+Y=\Z_m$. Two odd elements cover each even residue because $Y+Y=\Z_m$. This construction is effective when $Y$ has nearly as few elements as there are cosets of $X$.

Bevan, Erskine, and Lewis~\cite{BEL} use direct products to construct large directed circulants. Lee~\cite[Supplement~S9]{Lee} lifts sets whose distinct pair sums cover an odd cyclic group to larger cyclic groups. We use a lift in which reduction of one coordinate modulo a prime controls how many cosets the basis meets. For order three, we arrange for two such lifts to have a common subgroup.

\section{A lifted basis meeting every coset}
For a subset $B$ of an abelian group, write $B\rsum B=\{b+b':b,b'\in B,\ b\ne b'\}$. We call $B$ a \emph{restricted two-basis} of $G$ if $B\rsum B=G$. The restriction allows us to use two different slopes in every representation.

\begin{lemma}\label{lem:lift}
Let $B=\{b_1,\ldots,b_s\}$ be a restricted two-basis of $\Z_w$. Choose a prime $p>s$ with $p\nmid w$, and a common multiple $L$ of $w,1,\ldots,s$ with $p\nmid L$. For all sufficiently large $M$ coprime to $L$, set
\[
 P=pM,\qquad Q=pM-L,\qquad m=wQP.
\]
The group $G=\Z_w\times\Z_Q\times\Z_P$ is cyclic of order $m$. It contains a subgroup $X$ of order $wM$ and restricted two-bases $Y_0\subseteq Y$ such that $X+Y=G$ and
\begin{align}
 |Y_0|&\le spM+O(1), \label{eq:basecost}\\
 |Y|&\le (p^2+s-1)M+O(1). \label{eq:cost}
\end{align}
The constants may depend on $w,s,p,L$.
\end{lemma}

\begin{proof}
Since $P$ is coprime to $L$ and $Q=P-L$, the integers $P,Q,w$ are pairwise coprime. The Chinese remainder theorem gives the asserted cyclicity. Put $D=3sL$. Above $b_i$ take the points
\[
 (b_i,u,iu),\qquad -D\le u<Q+D,
\]
where the last two coordinates are read modulo $Q$ and $P$, respectively. Let $Y_0$ be the union of these $s$ sets. The number of parameters above each $b_i$ is $Q+2D$, giving~\eqref{eq:basecost}.

Fix $i<j$. We show that sums of points above $b_i$ and $b_j$ cover every point above $b_i+b_j$. For target coordinates $0\le x<Q$ and $0\le z<P$, first solve
\[
 u+v\equiv x\pmod Q,\qquad iu+jv\equiv z\pmod Q
\]
with $0\le u,v<Q$. The determinant $j-i$ divides $L$ and is coprime to $Q$, so a solution exists. Write $iu+jv=z+Qe$. Since $P=Q+L$ and $i,j\le s$, we have $|e|\le3s$ for all sufficiently large $M$.

Set $a=Le/(j-i)$. This is an integer and $|a|\le D$. The parameters $u-a$ and $v+a$ lie in the prescribed interval. Their sum is unchanged, while
\[
 i(u-a)+j(v+a)=z+Qe+(j-i)a=z+Pe.
\]
Thus the weighted sum has the required value modulo $P$. Every element of $\Z_w$ has a representation $b_i+b_j$ with $i<j$, so $Y_0$ is a restricted two-basis of $G$.

Now project $G$ onto $\Z_Q\times\Z_p$ by $(b,u,v)\mapsto(u,v\bmod p)$. Its kernel $X$ has order $wM$. For each $0\le x<Q$ the parameters $u=x$ give the images $(x,ix\bmod p)$ for $1\le i\le s$. Their second coordinates are distinct when $p\nmid x$ and all are zero when $p\mid x$. As $\lceil Q/p\rceil$ integers in the range are divisible by $p$, the number of missing images is at most
\[
 Q(p-s)+(s-1)\lceil Q/p\rceil .
\]
Adjoin to $Y_0$ one representative of each missing image. The resulting set $Y$ satisfies $X+Y=G$. Since $Q=pM-L$ and $\lceil Q/p\rceil\le M$, we get
\[
 |Y|\le s(Q+2D)+Q(p-s)+(s-1)\lceil Q/p\rceil
 \le (p^2+s-1)M+2sD. \qedhere
\]
\end{proof}

We next relate restricted two-bases to $m(2,k)$. In one direction a fixed restricted basis gives a construction for every sufficiently large $k$. In the other direction, a near-extremal ordinary basis can be made restricted by covering its diagonal sums separately.

\begin{lemma}\label{lem:restrict}
Write $L_2=\liminf_{k\to\infty}m(2,k)/k^2$ and $C=\limsup_{k\to\infty}m(2,k)/k^2$.
\begin{enumerate}
\item[\textup{(i)}] If $B$ is a restricted two-basis of $\Z_w$ of size $s$, then $L_2\ge w/s^2$.
\item[\textup{(ii)}] There exist restricted two-bases of sizes $s\to\infty$ in groups $\Z_w$ for which $w/s^2\to C$.
\end{enumerate}
\end{lemma}
\begin{proof}
For (i), fix $B,p,L$ in Lemma~\ref{lem:lift} and take $M\equiv1\pmod L$. Choose a constant $K$ so that $|Y_0|\le spM+K$ for all sufficiently large $M$ in this progression. For each large $k$, take the largest such $M$ with $spM+K\le k$. The spacing is fixed, so $M=k/(sp)+O(1)$. The group order is
\[
 w(pM-L)pM=wp^2M^2+O(M)=\frac{w}{s^2}k^2+O(k).
\]
It exceeds $k$ for all large $k$, so we can complete the generating set to size $k$. Taking the lower limit proves~(i).

For (ii), take $k\to\infty$ with $w=m(2,k)$ and $w/k^2\to C$. The quadratic lower bound of~\cite{JS} gives $C>0$. Counting pairs from $k$ generators together with zero gives $w\le\binom{k+2}{2}$, so $C$ is finite. Adjoin zero to an extremal generating set to obtain $A$ with $A+A=\Z_w$ and $k\le |A|\le k+1$. Only residues in $T=\{2a:a\in A\}$ can lack a representation by distinct elements of $A$.

By the small-basis theorem of Alon, Bukh, and Sudakov~\cite[Corollary~1.5(a)]{ABS}, each subset of $\Z_w$ of size at most $\sqrt w$ lies in $U+U$ for some $U$ of size $O(\sqrt w\log\log w/\log w)$. Here $|T|=O(\sqrt w)$. Partition $T$ into a bounded number of sets of at most $\lfloor\sqrt w\rfloor$ elements and take the union of their bases. This gives $U$ with $T\subseteq U+U$ and $|U|=o(\sqrt w)$.

There exists $v\in\Z_w$ with $2v\notin U-U$, since $|U-U|\le|U|^2=o(w)$ while the doubling map has at least $w/2$ values. Then $U+v$ and $U-v$ are disjoint, and their mixed sums contain $T$. It follows that
\[
 B=A\cup(U+v)\cup(U-v)
\]
is a restricted two-basis. Its size $s$ satisfies $k\le s\le k+1+2|U|=k+o(k)$, giving $w/s^2\to C$.
\end{proof}

\section{The quadratic bound}
Applying Lemma~\ref{lem:restrict}(i) to the sequence in part~\textup{(ii)} gives $L_2\ge C$. Since $L_2\le C$ by definition, $m(2,k)/k^2$ converges to $C$. To bound $C$ from below, we apply the parity construction to the bases of Lemma~\ref{lem:lift}.

\begin{proof}[Proof of \eqref{eq:quad}]
Fix a restricted two-basis of size $s$ in $\Z_w$, and choose $p,L$ as in Lemma~\ref{lem:lift}. Identify the lifted group with $\Z_m$ and take
\[
 E=\{2x:x\in X\}\ \cup\ \{1+2y:y\in Y\}\subseteq\Z_{2m}.
\]
Every odd residue is a sum of one element from each part because $X+Y=\Z_m$. Every even residue has the form $2+2z$ for some $z\in\Z_m$. Write $z=y+y'$ with distinct $y,y'\in Y$. Then $2+2z$ is the sum of the two distinct odd elements $1+2y$ and $1+2y'$. Hence $E$ is a restricted two-basis. Its parts have different parity, so $|E|=wM+|Y|$.

For each such $M$, Lemma~\ref{lem:restrict}(i) gives $L_2\ge 2m/|E|^2$. Letting $M$ tend to infinity through integers coprime to $L$, with $w,s,p,L$ fixed, and using~\eqref{eq:cost}, we get
\begin{equation}\label{eq:fquad}
 L_2\ge \frac{2wp^2}{(w+p^2+s-1)^2}.
\end{equation}

Choose the restricted two-bases in Lemma~\ref{lem:restrict}(ii). Since $w\le\binom{s}{2}$, at most one prime greater than $s$ divides $w$. The prime number theorem implies that each of the first three primes above $s$ is $(1+o(1))s$. We can therefore take $p\nmid w$ with $p/s\to1$. Divide the numerator and denominator on the right of~\eqref{eq:fquad} by $s^4$. Since $w/s^2\to C$, we obtain
\[
 C\ge \frac{2C}{(1+C)^2}.
\]
Dividing by $C>0$ gives $(1+C)^2\ge2$. Hence $C\ge\sqrt2-1$, proving~\eqref{eq:quad}.
\end{proof}

\section{The cubic bound}
We place two lifted bases in subgroups of one cyclic group. Two summands from one basis can reach any element of its subgroup. The third summand must therefore meet every coset of that subgroup.

\begin{proof}[Proof of \eqref{eq:cubic}]
Fix a restricted two-basis of size $s$ in $\Z_w$. Choose distinct primes $p_1,p_2>s$ not dividing $w$, and set
\[
 L=\operatorname{lcm}(w,1,\ldots,s,|p_2-p_1|).
\]
Both primes are coprime to $L$. Let $M$ run through the arithmetic progression given by
\[
 M\equiv1\pmod L,\qquad M\equiv0\pmod{p_1p_2}.
\]
The progression exists by the Chinese remainder theorem. For $i=1,2$ put
\[
 Q_i=p_iM-L,\qquad t_i=p_iQ_i,\qquad h=wM.
\]
Lemma~\ref{lem:lift} gives a restricted two-basis $Y_i$ of a cyclic group of order $ht_i$. It meets every coset of the subgroup of order $h$ and satisfies
\begin{equation}\label{eq:each}
 |Y_i|\le (p_i^2+s-1)M+O(1).
\end{equation}

We claim that $\gcd(t_1,t_2)=1$. Neither $p_i$ divides either $Q_j$, since $Q_j\equiv-L\pmod{p_i}$. A prime dividing both $Q_1$ and $Q_2$ would divide
\[
 p_2Q_1-p_1Q_2=(p_1-p_2)L.
\]
All prime factors on the right divide $L$, while $\gcd(Q_i,L)=1$. This proves the claim.

Let $N=ht_1t_2$, and let $G_i$ be the subgroup of order $ht_i$ in $\Z_N$. Their intersection $H$ has order $h$, and $G_1+G_2=\Z_N$, by coprimality of $t_1,t_2$. Identify the groups carrying $Y_i$ with $G_i$. Their subgroups of order $h$ both become $H$. Since $Y_2$ meets every coset of $H$ in $G_2$, we have $G_2=H+Y_2$, giving $G_1+Y_2=\Z_N$. Interchanging the indices gives $Y_1+G_2=\Z_N$. Therefore
\[
 (Y_1\rsum Y_1)+Y_2=\Z_N,\qquad Y_1+(Y_2\rsum Y_2)=\Z_N.
\]
In $\Z_{2N}$ take $2y$ for $y\in Y_1$ and $1+2z$ for $z\in Y_2$. Two even elements and one odd element cover all odd residues by the first equality. One even element and two odd elements cover all residues of the form $2+2x$, $x\in\Z_N$, by the second equality. These are all the even residues. Thus $|Y_1|+|Y_2|$ elements form a three-basis.

It remains to pass from this progression to every sufficiently large $k$. Put $a=p_1^2+p_2^2+2(s-1)$, keeping $s,w,p_1,p_2$ fixed. By~\eqref{eq:each}, the basis has at most $aM+K$ elements for a constant $K$. Take the largest admissible $M$ with $aM+K\le k$. The spacing is fixed, so $M=k/a+O(1)$. The group order is
\[
 2N=2wM\,p_1(p_1M-L)p_2(p_2M-L)=2wp_1^2p_2^2M^3+O(M^2).
\]
It exceeds $k$ for large $k$. Completing the generating set to size $k$ and taking the lower limit gives
\[
 \liminf_{k\to\infty}\frac{m(3,k)}{k^3}
 \ge\frac{2wp_1^2p_2^2}{\bigl(p_1^2+p_2^2+2(s-1)\bigr)^3}.
\]
Finally let $s\to\infty$ along the sequence in Lemma~\ref{lem:restrict}(ii). Of the first three primes above $s$, at least two do not divide $w$. Choose them as $p_1,p_2$, so $p_i/s\to1$ for each $i$. Dividing the numerator and denominator by $s^6$ gives the limit $2C/2^3=C/4$. This proves~\eqref{eq:cubic}.
\end{proof}

\section{Deleting elements from a basis of order three}\label{sec:delete}
\begin{proof}[Proof of Corollary~\ref{cor:delete}]
We use the two residue classes in our earlier deletion construction~\cite[proof of Theorem~3]{JS}. Let $m=m(2,k)$ and choose $k$ representatives $A\subseteq\{0,\ldots,m-1\}$ giving a basis of order two for $\Z_m$. Put
\[
 F=\{2a:a\in A\},\qquad D=\{2mj,\,2mj+1:j\ge1\}.
\]
The sets $F$ and $D$ are disjoint. An exact sum of $r$ members of $D$ lies in one of the residue classes $0,1,\ldots,r$ modulo $2m$. Conversely, fix $0\le i\le r$ and $q\ge r$. Write $q$ as a sum of $r$ positive integers and choose $i$ of the corresponding summands from the class $1$ modulo $2m$. This represents $2mq+i$ in exactly $r$ terms of $D$. Thus $\ord(D)=2m-1$.

To see that $\ord(D\cup F)\le3$, write a sufficiently large target as $2y+e$ with $e\in\{0,1\}$. Choose $j\le2$ members of $A$ whose sum is $y$ modulo $m$. Subtract their doubles and $2-j$ copies of $2m$ from the target. The remainder is sufficiently large and congruent to $e$ modulo $2m$, so it belongs to $D$. This is a representation by exactly three members of $D\cup F$. Deleting the $k$ elements of $F$ leaves $D$, proving $G_k(3)\ge 2m(2,k)-1$. Dividing by $k^2$ and using~\eqref{eq:quad} proves the corollary.
\end{proof}

For $k=3$, Corollary~\ref{cor:delete} gives $17$, since $m(2,3)=9$. Indeed, $\{1,3,4\}$ is a two-basis of $\Z_9$, and three generators together with zero give at most ten unordered pair sums. In $\Z_{10}$ an odd pair sum uses one even and one odd residue, so at most four such sums are available.

To obtain $G_3(3)\ge21$, take $D=\{22j,22j+1:j\ge1\}$ and $F=\{3,10,15\}$. Modulo $22$, the six pair sums from $F$ form $\{3,6,8,13,18,20\}$. Thus, writing $I_j=\{0,1,\ldots,j\}$, we have
\[
 I_3\ \cup\ (F+I_2)\ \cup\ (F+F+I_1)=\Z_{22}.
\]
Each residue thus has a three-term representation using at least one class from $D$. Increasing a summand in that class by multiples of $22$ gives every sufficiently large integer in the residue class. Hence $\ord(D\cup F)\le3$, while $\ord(D)=21$ by the preceding proof. This gives $G_3(3)\ge21$.

\section*{Declarations}
The authors designed the overall reduction strategy and developed the constructions and proofs. OpenAI's ChatGPT was used in checking the constructions and proofs, polishing some statements, and drafting the manuscript. The authors assume responsibility for all content.


\begin{thebibliography}{9}
\bibitem{ABS} N.~Alon, B.~Bukh, and B.~Sudakov, \emph{Discrete Kakeya-type problems and small bases}, Israel J. Math., 174 (2009), pp.~285--301.
\bibitem{BEL} D.~Bevan, G.~Erskine, and R.~Lewis, \emph{Large circulant graphs of fixed diameter and arbitrary degree}, Ars Math. Contemp., 13 (2017), pp.~275--291.
\bibitem{Jia} X.-D.~Jia, \emph{On the order of subsets of asymptotic bases}, J. Number Theory, 37 (1991), pp.~37--46.
\bibitem{JS} X.~Jia and J.~Shen, \emph{Extremal bases for finite cyclic groups}, SIAM J. Discrete Math., 31 (2017), pp.~796--804.
\bibitem{Lee} J.~Lee, \emph{Exact completion of locally few-distance sets in odd regular polygons}, preprint, 2026, \href{https://arxiv.org/abs/2611.38615}{arXiv:2611.38615}.
\end{thebibliography}
\end{document}